\documentclass[11pt]{amsart}
\usepackage[margin=2.8cm]{geometry}
\usepackage{amsmath,amssymb,amsthm}
\usepackage{booktabs}
\usepackage{placeins}
\usepackage[ruled,linesnumbered,noend]{algorithm2e}
\SetKwInOut{Input}{Input}\SetKwInOut{Output}{Output}
\SetKw{KwOr}{or}\SetKw{KwAnd}{and}
\newcommand{\algname}[1]{\textnormal{\textsc{#1}}}
\usepackage{graphicx}
\usepackage{xcolor}
\usepackage[colorlinks=true,linkcolor=blue!60!black,citecolor=blue!60!black,urlcolor=blue!60!black]{hyperref}

\newtheorem{theorem}{Theorem}[section]
\newtheorem{lemma}[theorem]{Lemma}
\newtheorem{proposition}[theorem]{Proposition}
\newtheorem{corollary}[theorem]{Corollary}
\newtheorem{question}[theorem]{Question}
\theoremstyle{definition}

\theoremstyle{remark}
\newtheorem{remark}[theorem]{Remark}

\newcommand{\Mob}{\mathrm{Mob}_\mu}
\newcommand{\cP}{\mathcal{P}}
\newcommand{\cS}{\mathcal{S}}
\newcommand{\cA}{\mathcal{A}}
\newcommand{\cB}{\mathcal{B}}
\newcommand{\cH}{\mathcal{H}}
\newcommand{\cF}{\mathcal{F}}
\newcommand{\cE}{\mathcal{E}}

\newcommand{\FigConvex}{%
\begin{figure}[ht]
\centering
\includegraphics{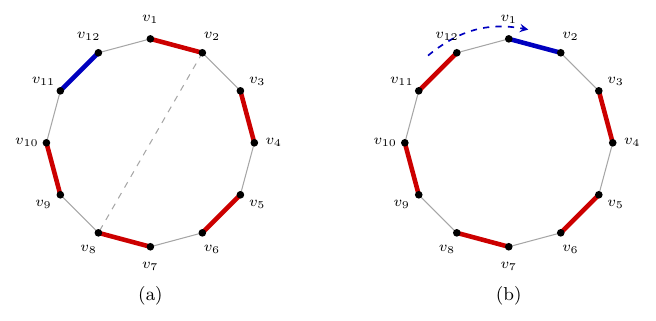}
\caption{The strategy in the proof of Theorem~\ref{thm:convex} for $n=12$.
Holes are drawn in red and the moving robot in blue.
(a) The initial holes $v_1v_2,v_3v_4,\dots,v_9v_{10}$; every segment that
is not a hole, such as the dashed segment $v_2v_8$, meets at most two of them.
(b) The configuration after the robot on $v_{11}v_{12}$ has moved to $v_1v_2$;
the holes are again five pairwise disjoint sides.}
\label{fig:convex}
\end{figure}}

\newcommand{\FigStruct}{%
\begin{figure}[ht]
\centering
\includegraphics{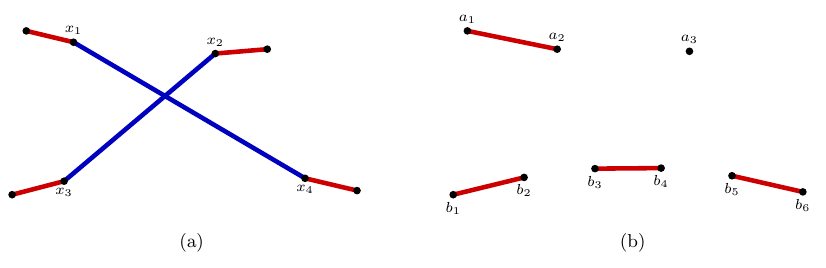}
\caption{Illustration of Lemma~\ref{lem:dc-struct}. (a) Four holes (red) with a transversal
$\{x_1,x_2,x_3,x_4\}$ having two points in each chain. Such a transversal is in
convex position. Its diagonals (blue) cross and together meet all four holes,
so for $n\ge9$ these holes do not form an admissible set. (b) For $n\ge9$, the
only possible shape of an admissible set of size four: one $A$-segment and three pairwise
vertex-disjoint $B$-segments, or vice versa.}
\label{fig:struct}
\end{figure}}

\newcommand{\FigStrategy}{%
\begin{figure}[ht]
\centering
\includegraphics{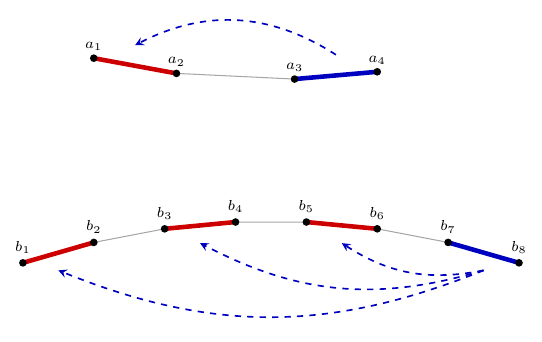}
\caption{The strategy in the proof of Theorem~\ref{thm:dc}(a) for $C_{4,8}$. The
initial holes (red) are $a_1a_2,b_1b_2,b_3b_4,b_5b_6$. The robot on $a_3a_4$
visits $a_1a_2$ and the robot on $b_7b_8$ visits $b_1b_2$, $b_3b_4$ and
$b_5b_6$, returning after each visit.}
\label{fig:strategy}
\end{figure}}

\newcommand{\FigCycle}{%
\begin{figure}[ht]
\centering
\includegraphics{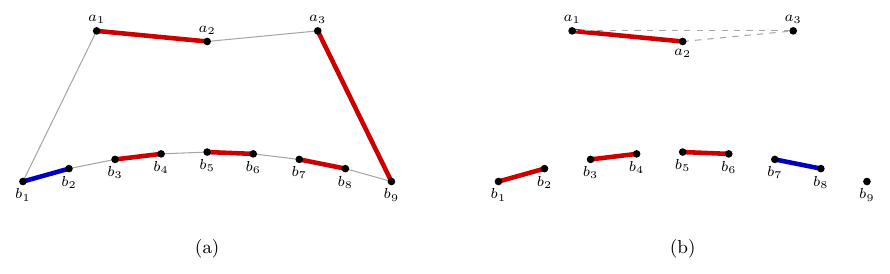}
\caption{The double chain $C_{3,9}$. (a) The clean Hamiltonian cycle of
Lemma~\ref{lem:dc-cycle}: five alternate edges are holes (red) and the robot on
a sixth edge (blue) visits them. (b) An admissible set of size four: the
$B$-holes can be visited by the robot on $b_7b_8$, but the hole $a_1a_2$ can
only be filled by a robot coming from an $A$-segment disjoint from $a_1a_2$,
and both other $A$-segments (dashed)
meet $a_1a_2$. By Theorem~\ref{thm:dc} and Proposition~\ref{prop:dc-mu},
$\mathrm{Mob}_\mu(D(C_{3,9}))=\binom{12}{2}-5<\mu(D(C_{3,9}))$.}
\label{fig:cycle}
\end{figure}}

\begin{document}

\title[Mobile mutual-visibility differs from the static variants]{Mobile mutual-visibility of disjointness graphs of segments differs from the static visibility variants}


\makeatletter
\def\shortauthors{C.~NDJATCHI, T.~IBARRA-P\'EREZ, H.~S\'EKA, H.~C.~CORREA-AGUADO AND V.~H.~CARRERA-ESCOBEDO}
\makeatother
\maketitle

\begin{center}
\textbf{Christophe Ndjatchi$^{1,*}$, Teodoro Ibarra-P\'erez$^{2}$, Hippolyte S\'eka$^{3}$, Hans Christian
Correa-Aguado$^{2}$ and V.~H.~Carrera-Escobedo$^{1}$}
\end{center}

\smallskip
{\small
\noindent
\begin{tabular}{@{}r@{\ \ }p{0.92\textwidth}@{}}
$^1$ & Academia de F\'isico-Matem\'aticas, UPIIZ, IPN, C.P.~98160, Zacatecas,
M\'exico\\[2pt]
$^2$ & Academia de Ingenier\'ia, UPIIZ, IPN, C.P.~98160, Zacatecas, M\'exico\\[2pt]
$^3$ & Laboratoire Sciences Exactes \& Mod\'elisation, Institut National Polytechnique
F\'elix Houphou\"et-Boigny, BP~1093 Yamoussoukro, C\^ote d'Ivoire\\[6pt]
$^*$ & \textbf{Correspondence:} Email: \texttt{mndjatchi@ipn.mx}
\end{tabular}
}

\bigskip
\begin{abstract}
Given a connected graph $G$, a set $U$ of vertices is a mutual-visibility set if
any two vertices of $U$ are joined by a shortest path with no internal vertex in
$U$. Dettlaff, Lema\'nska, Rodr\'iguez-Vel\'azquez and Yero introduced a mobile
version of this notion. Robots stand on a mutual-visibility set and move one at
a time along edges. After each move the occupied vertices must still form a
mutual-visibility set, and every vertex has to be visited at some point. The
largest number of robots for which this is possible is denoted by $\Mob(G)$. We
study this number for the disjointness graph $D(P)$ of the segments spanned by
a set $P$ of $n$ points in general position in the plane. For $n$ large we show
that $\binom n2-5\le\Mob(D(P))\le\binom n2-4$. For $n\ge12$ points in convex
position, $\Mob(D(C_n))=\binom n2-5$. For a double chain $C_{p,q}$ with
$p+q=n\ge12$, $\Mob(D(C_{p,q}))$ equals $\binom n2-4$ when $\min\{p,q\}\ge4$
and $\max\{p,q\}\ge8$, and $\binom n2-5$ otherwise. The mutual-visibility
number and its total, outer and dual variants coincide for all but finitely many
order types, but the mobile number is smaller than all of them on infinitely
many double chains. This gives a partial answer, for disjointness graphs, to a
problem of Dettlaff et al.\ on the graphs $G$ with $\Mob(G)=\mu(G)$. Finally,
we show that $\Mob(D(P))\ge\binom n2-9$ for $5\le n\le9$ and for $n\ge412$.
\end{abstract}

% =====================================================================
\section{Introduction}\label{sec:intro}

Throughout this paper, all graphs are finite and simple. Let $G$ be a graph
with vertex set $V(G)$ and edge set $E(G)$, and let $u,v\in V(G)$. A
\emph{$u$--$v$ path} in $G$ is a sequence of distinct vertices that starts at $u$, ends at $v$, and in which
consecutive vertices are adjacent. Its \emph{length} is its number of edges,
and its vertices other than $u$ and $v$ are its \emph{internal} vertices. A
\emph{shortest} $u$--$v$ path is one of minimum length. This length is the
\emph{distance} between $u$ and $v$, and the \emph{diameter}
$\operatorname{diam}(G)$ is the largest distance between two vertices of $G$.

Let $G$ be a connected graph and $U\subseteq V(G)$. Two vertices $u,v\in U$ are
\emph{$U$-visible} if $G$ has a shortest $u$--$v$ path none of whose internal
vertices belongs to $U$, and $U$ is a \emph{mutual-visibility set} if any two of
its vertices are $U$-visible. The \emph{mutual-visibility number} $\mu(G)$ is the
size of a largest mutual-visibility set of $G$. The notion goes back to Di
Stefano~\cite{DiS22}, and a large literature has grown around it. We refer
to~\cite{CDDHKY23,CDKY24} and the references there.

A dynamic version was proposed by Dettlaff, Lema\'nska, Rodr\'iguez-Vel\'azquez
and Yero~\cite{DLRY}. Robots sit on the vertices of a mutual-visibility set. At
each step one robot slides along an edge to an unoccupied vertex, and after
every move the occupied vertices must still form a mutual-visibility set. The
initial set is \emph{mobile} if some sequence of such moves brings a robot to
every vertex of $G$ at some moment. The \emph{mobile mutual-visibility number}
$\Mob(G)$ is the size of a largest mobile mutual-visibility set. For every graph $G$ with at
least two vertices, $2\le\Mob(G)\le\mu(G)$, and $\Mob(G)=2$ if and only if $G$
is a tree~\cite[(1.1) and Theorem~3.4]{DLRY}.

The mobile version models a team of robots that has to explore a network: every
vertex must be visited, and at every moment any two robots must see each other
along a shortest path that contains no other robot. This requirement can be
much stronger than mutual-visibility. For example, let $K_{1,k}$ be the star
with $k\ge2$ leaves. The $k$ leaves form a mutual-visibility set, because any
two of them are joined by the path through the centre, which is unoccupied. So
$\mu(K_{1,k})\ge k$, whereas $\Mob(K_{1,k})=2$ because $K_{1,k}$ is a tree.
For $k\ge3$, the robots on the leaves cannot move at all: a robot that moves to
the centre blocks the paths between the other robots. Hence
$\mu(G)-\Mob(G)$ can be arbitrarily large. A large mutual-visibility set may be
\emph{frozen}: either no robot can move, or some vertex can never be reached.
So $\mu(G)$ alone does not tell how many robots can explore $G$. To compute
$\Mob(G)$ one has to understand not only single mutual-visibility sets but
also how they can be changed into one another by moves.

The authors of~\cite{DLRY} computed this parameter for several graph classes and
showed that the corresponding decision problem is NP-hard. Several problems left
open in~\cite{DLRY} were solved in~\cite{STEKB}. The list of open problems at the
end of~\cite{DLRY} includes the following one, which is the starting point of
the present paper.

\begin{quote}
\textbf{Problem (P2) of~\cite{DLRY}.} Characterize the graphs $G$ with
$\Mob(G)=\mathrm{Mob}_{gp}(G)$, and the graphs $G$ with $\Mob(G)=\mu(G)$.
\end{quote}

\noindent Here $\mathrm{Mob}_{gp}(G)$ is the mobile general position number. Since
$\Mob(G)\le\mu(G)$ for every graph, the second part of~(P2) asks when the mobility
requirement costs nothing. A complete answer for all graphs seems out of reach,
and it is natural to look first at families of graphs for which $\mu(G)$ is
well understood. Disjointness graphs of segments are such a family (see below),
and in this paper we study~(P2) for them.

Let $P$ be a set of $n\ge 3$ points in general position in the plane (no three
collinear). A set of points is in \emph{convex position} if none of its points
lies in the convex hull of the others. Each of the $\binom n2$ closed segments joining two points of $P$
is a vertex of the \emph{disjointness graph of segments} $D(P)$, and two such
segments are adjacent when they do not intersect. Araujo, Dumitrescu, Hurtado,
Noy and Urrutia~\cite{ADHNU05} introduced $D(P)$ as a geometric analogue of the
Kneser graph $KG(n,2)$. It is connected if and only if $n\ge5$ (see, for
instance,~\cite{EVLNR21}). The mutual-visibility number of $D(P)$ was studied
by Lea\~nos, Lomel\'i-Haro, Ndjatchi and R\'ios-Castro~\cite{LLNR}. We use the
following results from that paper:
\begin{itemize}
\item $\operatorname{diam}(D(P))=2$ for $n\ge9$~\cite[Theorem~1.1]{LLNR};
\item $\mu(D(P))\ge\binom n2-9$ for every $n\ge5$, and equality holds for a
  certain set of $7$ points~\cite[Theorem~1.2 and Proposition~1.3]{LLNR};
\item for $n$ large enough,
  \begin{equation}\label{eq:window}
   \binom n2-5\ \le\ \mu(D(P))\ \le\ \binom n2-4
  \end{equation}
  \cite[Theorem~1.4]{LLNR}, and both bounds are attained: by sets $C_n$ of
  $n\ge10$ points in convex position~\cite[Proposition~1.5]{LLNR}, and by
  double chains $C_{p,q}$ with $\min\{p,q\}\ge2$ and $\max\{p,q\}\ge6$
  \cite[Proposition~1.6]{LLNR}, \cite[Theorem~1.3]{LLNR2}.
\end{itemize}
In a second paper~\cite{LLNR2}, the same authors studied the total, outer and
dual mutual-visibility numbers $\mu_t,\mu_o,\mu_d$ introduced
in~\cite{CDDHKY23}. They computed $\tau(D(P))$ for every
$\tau\in\{\mu,\mu_d,\mu_o,\mu_t\}$ when $P$ is $C_n$ or $C_{p,q}$, and proved
that these four parameters of $D(P)$ coincide for all but finitely many order
types~\cite[Theorem~1.4 and Corollary~1.2]{LLNR2}.

In this paper we study the mobile mutual-visibility number of $D(P)$.
Throughout, $N:=\binom n2$. For these graphs the question has an additional
interest. The four static parameters $\mu,\mu_d,\mu_o,\mu_t$ of $D(P)$
coincide for all but finitely many order types, so for large $n$ they all take
the same value. The mobile parameter does not. For example,
for every $n\ge12$ the double chains $C_{2,n-2}$ and $C_{4,n-4}$ have the same
value $N-4$ of all four static parameters, but
$\Mob(D(C_{2,n-2}))=N-5$ and $\Mob(D(C_{4,n-4}))=N-4$ (Theorem~\ref{thm:dc}
and Corollary~\ref{cor:separation}). So the mobile parameter detects
geometric differences between point sets that the static parameters miss.

Our first result says that the window
\eqref{eq:window} is also valid for the mobile parameter.

\begin{theorem}\label{thm:general}
Let $P$ be a set of $n$ points in general position in the plane.
\begin{enumerate}
\item[(a)] If $n\ge 9$, then $\Mob(D(P))\le N-4$.
\item[(b)] If $P$ contains $12$ points in convex position, then
  $\Mob(D(P))\ge N-5$. In particular, $\Mob(D(P))\ge N-5$ for every
  $n\ge 80{,}940$.
\end{enumerate}
\end{theorem}

\noindent Since $D(P)$ is not a tree for $n\ge5$, the general bounds above give
only $\Mob(D(P))\ge3$. Theorem~\ref{thm:general} shows that $\Mob(D(P))$ is in
fact very close to the number $N$ of vertices of $D(P)$: at most five segments
need to be left unoccupied when $n$ is large.

Our main results determine $\Mob(D(P))$ for the two families that show that
\eqref{eq:window} is best possible.

\begin{theorem}\label{thm:convex}
Let $C_n$ be a set of $n\ge 5$ points in convex position. Then
$\Mob(D(C_n))=N-5$ for every $n\ge 12$. For $5\le n\le 11$ the values of
$\Mob(D(C_n))$ are given in Table~\ref{tab:convex}, and in each of these cases
$\Mob(D(C_n))<\mu(D(C_n))$.
\end{theorem}

\begin{theorem}\label{thm:dc}
Let $p,q\ge1$ be integers and $n=p+q$.
\begin{enumerate}
\item[(a)] If $n\ge 9$, then $\Mob(D(C_{p,q}))=N-4$ if and only if
  $\min\{p,q\}\ge 4$ and $\max\{p,q\}\ge 8$.
\item[(b)] If $n\ge 12$, then
\[
\Mob(D(C_{p,q}))=
\begin{cases}
N-4, & \text{if } \min\{p,q\}\ge 4 \text{ and } \max\{p,q\}\ge 8,\\
N-5, & \text{otherwise.}
\end{cases}
\]
\end{enumerate}
For $5\le n\le 11$ the values of $\mu(D(C_{p,q}))$ and $\Mob(D(C_{p,q}))$ are
given in Table~\ref{tab:dc}.
\end{theorem}

By~\cite[Theorem~1.3]{LLNR2}, if $n=p+q\ge12$, then
$\tau(D(C_{p,q}))=N-4$ for every $\tau\in\{\mu,\mu_d,\mu_o,\mu_t\}$ when
$\min\{p,q\}\ge2$, and $\tau(D(C_{p,q}))=N-5$ when $\min\{p,q\}=1$ (see
also Proposition~\ref{prop:dc-mu}). Comparing with Theorem~\ref{thm:dc}(b) we obtain the
following.

\begin{corollary}\label{cor:separation}
Let $p,q\ge1$ with $n=p+q\ge12$, and let $\tau\in\{\mu,\mu_d,\mu_o,\mu_t\}$.
Then
\[
\Mob(D(C_{p,q}))<\tau(D(C_{p,q}))
\]
if and only if either $\min\{p,q\}\in\{2,3\}$, or $(p,q)$ is, up to order,
one of $(5,7)$, $(6,6)$, $(6,7)$, $(7,7)$. In these cases
$\Mob(D(C_{p,q}))=N-5$ and $\tau(D(C_{p,q}))=N-4$.
\end{corollary}

So both bounds in~\eqref{eq:window} are tight for $\Mob$ as well.
Remark~\ref{rem:P2} below explains why the mobile parameter differs from the
static ones on an infinite family of point sets.

For large $n$ the difference between the mobile parameter and the static ones
is at most one, and for convex sets and double chains we know exactly when it is
zero. This is our answer to the second part of~(P2) for disjointness graphs.

\begin{corollary}\label{cor:P2}
Let $\tau\in\{\mu,\mu_d,\mu_o,\mu_t\}$. If $n$ is large enough, then every set
$P$ of $n$ points in general position satisfies
\[
\tau(D(P))-1\le\Mob(D(P))\le\tau(D(P)),
\]
and $\Mob(D(P))=\tau(D(P))$ whenever $\mu(D(P))=N-5$. For $n\ge12$, equality
$\Mob(D(P))=\tau(D(P))$ also holds when $P=C_n$, and when $P=C_{p,q}$ with
$(p,q)$ not among the pairs of Corollary~\ref{cor:separation}. For those
pairs, $\Mob(D(P))=\tau(D(P))-1$.
\end{corollary}

\begin{proof}
By~\cite[Theorem~1.4]{LLNR2}, if $n$ is large enough, then
$N-5\le\mu(D(P))=\mu_d(D(P))=\mu_o(D(P))=\mu_t(D(P))\le N-4$. By
Theorem~\ref{thm:general}(b), $\Mob(D(P))\ge N-5$ for $n$ large enough, and
$\Mob(D(P))\le\mu(D(P))$ always. Hence
$\Mob(D(P))\le\tau(D(P))\le N-4\le\Mob(D(P))+1$, and if $\mu(D(P))=N-5$, then
$N-5\le\Mob(D(P))\le\tau(D(P))=N-5$. For $P=C_n$ with $n\ge12$, both
parameters equal $N-5$ by Theorem~\ref{thm:convex}
and~\cite[Theorem~1.2(3)]{LLNR2}. For double chains, the statement follows from
Theorem~\ref{thm:dc}(b), Corollary~\ref{cor:separation}
and~\cite[Theorem~1.3(11),(12)]{LLNR2}.
\end{proof}

\begin{remark}\label{rem:P2}
The equality $\Mob(D(P))=\tau(D(P))$ does not hold for all sufficiently large
$P$: for every $n\ge12$ the double chain $C_{2,n-2}$ satisfies
$\Mob(D(C_{2,n-2}))=N-5<N-4=\tau(D(C_{2,n-2}))$. The reason is visible in the
proof of~\cite[Theorem~1.4]{LLNR2}. There it is shown that if $\mu(D(P))=N-4$,
then any set of four segments whose removal leaves a mutual-visibility set
also works for $\mu_d$, $\mu_o$ and $\mu_t$. This is a condition on a single
set. For $\Mob$ the robots must also be able to reach every hole, and for
$C_{p,q}$ with $\min\{p,q\}\in\{2,3\}$ no set of four holes allows this
(Theorem~\ref{thm:dc}(a); see Figure~\ref{fig:cycle}(b) for $C_{3,9}$). So, for large $n$, the cases
$\Mob(D(P))=\tau(D(P))$ and $\Mob(D(P))=\tau(D(P))-1$ both occur infinitely
often, and Corollary~\ref{cor:P2} cannot be improved to an equality.
\end{remark}

For small $n$ the behaviour is even less regular: comparing our computations with
the values of $\mu_t$ in~\cite[Theorems~1.2 and~1.3]{LLNR2}, we have
$\Mob(D(C_{1,4}))=4>0=\mu_t(D(C_{1,4}))$ and $\Mob(D(C_9))=28>27=\mu_t(D(C_9))$,
whereas $\Mob(D(C_{4,4}))=20<21=\mu_t(D(C_{4,4}))$ and
$\Mob(D(C_{10}))=38<40=\mu_t(D(C_{10}))$. So $\Mob$ and $\mu_t$ are
incomparable on disjointness graphs of segments.

The paper is organized as follows. Section~\ref{sec:prelim} contains
definitions and general lemmas. In particular, Lemma~\ref{lem:four} describes
the sets of four segments whose removal leaves a mutual-visibility set.
Theorem~\ref{thm:general} is proved in Section~\ref{sec:general},
Theorem~\ref{thm:convex} in Section~\ref{sec:convex}, and
Theorem~\ref{thm:dc} in Section~\ref{sec:dc}, where we also show that the value $\binom n2-4$ needs at least $11$ points and is reached by a set of $11$ points that is not a double chain (Proposition~\ref{prop:eleven}). Section~\ref{sec:comp} describes the computations behind
the small cases. Section~\ref{sec:nine} deals with the lower bound
$\binom n2-9$, and Section~\ref{sec:final} contains concluding remarks.

% =====================================================================
\section{Preliminaries}\label{sec:prelim}

\subsection{Segments}
Throughout, $P$ is a set of $n$ points in general position in the plane and
$\cP$ is the set of the $N=\binom n2$ segments with endpoints in $P$. We do not
distinguish between a segment and the corresponding vertex of $D(P)$, and we
regard a segment as a closed subset of the plane, so that $a\cap b$ and $a\cup b$
have their usual meaning. For distinct points $x,y$, $\ell(xy)$ denotes the line
through $x$ and $y$. Two segments are \emph{vertex-disjoint} if they have no common
endpoint. If two segments of $\cP$ intersect, their intersection is a single
point, and if this point is an interior point of both, we say that they
\emph{cross}. A segment is \emph{clean} if no segment of $\cP$ crosses it.
Two sets of $n$ points have the same \emph{order type} if their points can be
labelled so that every triple of points has the same orientation (clockwise or
counterclockwise) in both sets. Whether two segments intersect depends only on
the orientations of the triples formed by their endpoints, so $D(P)$ depends
only on the order type of $P$.

Let $Q\subseteq P$ be a set of $k\ge3$ points in convex position. The convex
hull of $Q$ is a convex polygon whose vertices are the points of $Q$. If
$q_1,\dots,q_k$ are these vertices in cyclic order, the \emph{sides} of the
convex hull of $Q$ are the $k$ segments $q_1q_2,q_2q_3,\dots,q_kq_1$, and its
\emph{boundary} is the union of the sides. Two sides meet if and only if they
are consecutive, and then they meet only at their common vertex. Every side of
the convex hull of $P$ itself is clean: all points of $P$ lie on the same side
of the line through such a side, while a segment crossing it would need
endpoints on both sides of this line. A side of the convex hull of a proper
subset $Q$ need not be clean, because points of $P\setminus Q$ may lie on both
sides of it.

\begin{remark}\label{rem:clean}
If $e\in\cP$ is clean and $s\in\cP\setminus\{e\}$, then $s\cap e\ne\emptyset$
if and only if $s$ and $e$ share an endpoint. Indeed, by general position no
point of $P$ lies in the interior of a segment of $\cP$, so if $s$ and $e$ meet
at a point which is not a common endpoint, they cross. In particular, two clean
segments are disjoint if and only if they are vertex-disjoint.
\end{remark}

Let $\cS=\{s_1,\dots,s_k\}\subseteq\cP$ consist of pairwise vertex-disjoint
segments. A \emph{transversal} of $\cS$ is a set $\{x_1,\dots,x_k\}\subseteq P$
obtained by choosing one endpoint $x_i$ of $s_i$ for each $i$. So a
transversal has exactly $k$ points and contains exactly one endpoint of each
element of $\cS$. For example, if $\cS=\{x_1y_1,x_2y_2,x_3y_3\}$ with six distinct
endpoints, then $\{x_1,y_2,x_3\}$ is a transversal of $\cS$, whereas
$\{x_1,y_1,x_2\}$ is not.

\subsection{Mutual-visibility and admissible sets}
We call a set $\cS\subseteq\cP$ \emph{admissible} if $\cP\setminus\cS$ is a
mutual-visibility set of $D(P)$. With this language, $\mu(D(P))=N-\min\{|\cS|:\cS\text{
admissible}\}$. Every subset of a mutual-visibility set is a mutual-visibility
set~\cite{CDDHKY23}, so every superset of an admissible set is admissible.

\begin{lemma}\label{lem:criterion}
Let $\cS\subseteq\cP$.
\begin{enumerate}
\item[(a)] If for every two segments $a,b\in\cP\setminus\cS$ with
  $a\cap b\neq\emptyset$ there is $f\in\cS$ with $f\cap(a\cup b)=\emptyset$,
  then $\cS$ is admissible.
\item[(b)] If $n\ge 9$ and $\cS$ is admissible, then for every two segments
  $a,b\in\cP\setminus\cS$ with $a\cap b\ne\emptyset$ there is $f\in\cS$ with
  $f\cap(a\cup b)=\emptyset$.
\end{enumerate}
\end{lemma}

\begin{proof}
(a) Let $a,b\in\cP\setminus\cS$ be distinct. If $a\cap b=\emptyset$, they are
adjacent. Otherwise there is $f\in\cS$ disjoint from $a\cup b$, and $a\,f\,b$ is
a shortest $a$--$b$ path whose only internal vertex is not occupied. So
$\cP\setminus\cS$ is a mutual-visibility set. This is a special case
of~\cite[Lemma~3.1]{LLNR} (see also~\cite[Lemma~1.1]{LLNR2}).

(b) By~\cite[Theorem~1.1]{LLNR}, $\operatorname{diam}(D(P))=2$. So if
$a\cap b\ne\emptyset$, every shortest $a$--$b$ path has the form $a\,f\,b$ with
$f\cap(a\cup b)=\emptyset$. Since $a$ and $b$ are
$(\cP\setminus\cS)$-visible, at least one such $f$ is not occupied, that is,
$f\in\cS$. The same argument is used in the proof of~\cite[Theorem~1.4]{LLNR}
and in~\cite[Proposition~1.4]{LLNR2}.
\end{proof}

\begin{lemma}\label{lem:five}
Let $\cF$ be a set of five pairwise disjoint segments of $\cP$. Then $\cF$ is
admissible in each of the following cases:
\begin{enumerate}
\item[(i)] the elements of $\cF$ are clean;
\item[(ii)] there is $Q\subseteq P$ in convex position such that the elements
  of $\cF$ are sides of the convex hull of $Q$.
\end{enumerate}
\end{lemma}

\begin{proof}
Case (i) is shown in the proof of~\cite[Proposition~3.10]{LLNR} (see
also~\cite[Proposition~1.5]{LLNR2}). In case (ii), let $Q'$ be the set of the
ten endpoints of the elements of $\cF$. Then $Q'$ is in convex position, every
element of $\cF$ is a side of the convex hull of $Q'$, and if $v_1,\dots,v_{10}$
are the points of $Q'$ in a suitable cyclic order, then
$\cF=\{v_{2i-1}v_{2i}:i\in[5]\}$. This set is shown to be admissible in the
proof of the lower bound of~\cite[Theorem~1.4]{LLNR}.
\end{proof}

\begin{corollary}[{\cite[Proposition~1.3 and Theorem~1.2]{LLNR2}}]\label{cor:mu}
If $n\ge9$, then $\mu(D(P))\le N-4$. If, moreover, $P$ is in convex position,
then $\mu(D(P))\le N-5$.
\end{corollary}

\begin{proof}
For $n\ge9$ we have $\operatorname{diam}(D(P))=2$~\cite[Theorem~1.1]{LLNR}, so
the first statement is~\cite[Proposition~1.3]{LLNR2}. For points in convex
position, \cite[Theorem~1.2(2),(3)]{LLNR2} gives $\mu(D(C_9))=\binom92-7$ and
$\mu(D(C_n))=\binom n2-5$ for $n\ge10$.
\end{proof}

The next lemma collects what we need about admissible sets with at most four
segments.

\begin{lemma}[cf.~{\cite[Propositions~1.3 and~1.4]{LLNR2}}]\label{lem:four}
Let $n\ge 9$ and let $\cS\subseteq\cP$ be admissible with $|\cS|\le 4$. Then
$|\cS|=4$, the four segments of $\cS$ are pairwise disjoint (in particular,
pairwise vertex-disjoint), and no transversal of $\cS$ is in convex position.
\end{lemma}

\begin{proof}
By Corollary~\ref{cor:mu}, no admissible set has at most three segments, so
$|\cS|=4$. By~\cite[Proposition~1.4]{LLNR2},
the four segments of $\cS$ are pairwise disjoint.

Let $\cS=\{s_1,s_2,s_3,s_4\}$, and let $\{x_1,x_2,x_3,x_4\}$ be a transversal
of $\cS$, with $x_i$ an endpoint of $s_i$. Suppose that this transversal is in
convex position. Its two diagonals $a$ and $b$ cross, so $a\cap b\ne\emptyset$.
Neither of them is in $\cS$. Indeed, a diagonal $x_ix_j$ ($i\ne j$) shares the
endpoint $x_i$ with $s_i$ and is different from $s_i$, because $x_j$ is not an
endpoint of $s_i$. Since the elements of $\cS$ are pairwise vertex-disjoint,
$x_ix_j\notin\cS$. Finally, $a\cup b$ contains $x_1,\dots,x_4$, and hence meets
every element of $\cS$. This contradicts Lemma~\ref{lem:criterion}(b).
\end{proof}

\subsection{Mobile mutual-visibility}
Let $G$ be a connected graph. Robots are placed on the vertices of a
mutual-visibility set $U$ of $G$, at most one robot per vertex. A \emph{legal
move} takes one robot from its vertex $u$ to an unoccupied neighbour $w$ of $u$
in such a way that the new set of occupied vertices
$(U\setminus\{u\})\cup\{w\}$ is again a mutual-visibility set. The set $U$ is a
\emph{mobile mutual-visibility set} if there is a finite sequence of legal moves
such that every vertex of $G$ is occupied at some moment, and $\Mob(G)$ is the
largest size of a mobile mutual-visibility set~\cite{DLRY}. Since the initial
set is a mutual-visibility set, $\Mob(G)\le\mu(G)$.

For $G=D(P)$ it is convenient to describe a configuration $U$ by its set of
\emph{holes} $\cH=\cP\setminus U$, which is admissible. A legal move of a robot
from $g$ to $f$ replaces $\cH$ by $(\cH\setminus\{f\})\cup\{g\}$, where $f\in\cH$,
$g\notin\cH$, $f\cap g=\emptyset$, and the new hole set is admissible. A move
is always reversible: the robot may move back from $f$ to $g$, restoring a
configuration that was already legal.

\begin{lemma}[Return lemma]\label{lem:return}
Let $U$ be a mutual-visibility set of a connected graph $G$. Suppose that for
every $f\in V(G)\setminus U$ there is $u_f\in U$ adjacent to $f$ such that
$(U\setminus\{u_f\})\cup\{f\}$ is a mutual-visibility set. Then $U$ is a mobile
mutual-visibility set, and so $\Mob(G)\ge|U|$.
\end{lemma}

\begin{proof}
Let $f_1,\dots,f_k$ be the vertices not in $U$. In round $j$, the robot on
$u_{f_j}$ moves to $f_j$ and then back to $u_{f_j}$. The first move is legal by
hypothesis, and the second one is legal because $u_{f_j}$ is then unoccupied and
the resulting occupied set is $U$. After round $k$ every vertex of $G$ has been
occupied.
\end{proof}

% =====================================================================
\section{General bounds: proof of Theorem~\ref{thm:general}}\label{sec:general}

\begin{proof}[Proof of Theorem~\ref{thm:general}]
(a) By Corollary~\ref{cor:mu}, $\Mob(D(P))\le\mu(D(P))\le N-4$.

(b) Let $Q=\{q_1,\dots,q_{12}\}\subseteq P$ be in convex position, labelled in
cyclic order around its convex hull, and let $s_i=q_iq_{i+1}$ (indices modulo
$12$) be the sides of the convex hull of $Q$. Two sides with no common endpoint
are disjoint. Put
\[
\cF_0=\{s_1,s_3,s_5,s_7,s_9\},\qquad U=\cP\setminus\cF_0,\qquad g=s_{11}.
\]
The elements of $\cF_0$ are pairwise disjoint sides of the convex hull of $Q$, so
$\cF_0$ is admissible by Lemma~\ref{lem:five}(ii), and $|U|=N-5$. Let
$f\in\cF_0$. Then $g\in U$ and $g\cap f=\emptyset$, since $g$ and $f$ are sides
with no common endpoint. In addition,
$(U\setminus\{g\})\cup\{f\}=\cP\setminus\big((\cF_0\setminus\{f\})\cup\{g\}\big)$,
and $(\cF_0\setminus\{f\})\cup\{g\}$ again consists of five pairwise disjoint
sides of the convex hull of $Q$, so it is admissible by
Lemma~\ref{lem:five}(ii). By Lemma~\ref{lem:return}, $U$ is a mobile
mutual-visibility set and $\Mob(D(P))\ge N-5$.

By the Erd\H{o}s--Szekeres theorem~\cite{ES35}, every large enough set of
points in general position contains $12$ points in convex position. The bound
of Mojarrad and Vlachos~\cite{MV16}, recalled in Section~\ref{sec:nine}, shows
that $\binom{19}{10}-\binom{16}{9}+2=80{,}940$ points are enough. This gives
the last statement.
\end{proof}

Thus only one robot moves: it starts on $s_{11}$, goes to each of the five
holes in turn and comes back to $s_{11}$ after each visit
(Figure~\ref{fig:convex}).

% =====================================================================
\section{Points in convex position: proof of Theorem~\ref{thm:convex}}\label{sec:convex}

Let $C_n=\{v_1,\dots,v_n\}$ be in convex position, labelled in clockwise order.
The \emph{sides} $v_iv_{i+1}$ (indices modulo $n$) are clean, being edges of
the convex hull.

\begin{proof}[Proof of Theorem~\ref{thm:convex}]
Let $n\ge12$. By Corollary~\ref{cor:mu},
$\Mob(D(C_n))\le\mu(D(C_n))\le N-5$. The lower bound $\Mob(D(C_n))\ge N-5$ is
Theorem~\ref{thm:general}(b) applied with $Q=\{v_1,\dots,v_{12}\}$. Here the
holes $v_1v_2,v_3v_4,\dots,v_9v_{10}$ and the moving robot on $v_{11}v_{12}$
are sides of $C_n$ (Figure~\ref{fig:convex}). The values for $5\le n\le 11$
are computed in Section~\ref{sec:comp}.
\end{proof}

\FigConvex

\begin{remark}\label{rem:convex-sharp}
The threshold $n\ge12$ in Theorem~\ref{thm:convex} is sharp: for $n=10$ and
$n=11$ we have $\mu(D(C_n))=N-5$ by~\cite[Proposition~1.5]{LLNR}, but
$\Mob(D(C_n))=N-7$ and $N-6$, respectively (Table~\ref{tab:convex}). For
$n\le11$ the one-robot strategy above is not available: for $n\le9$ there are
not even five pairwise disjoint sides, and for $n\in\{10,11\}$ five pairwise
disjoint sides leave no sixth side disjoint from all of them. For
$5\le n\le 11$ the optimal strategies found by the computer require several
robots to move.
\end{remark}

\begin{corollary}\label{cor:convex}
For every $n\ge5$,
$\binom n2-9\le\Mob(D(C_n))\le\binom n2-5$. The lower bound is attained exactly
for $n\in\{7,8\}$, and the upper bound exactly for $n\ge 12$.
\end{corollary}

\begin{proof}
For $n\ge12$ this is Theorem~\ref{thm:convex}, and for $5\le n\le 11$ it can be
read off from Table~\ref{tab:convex}.
\end{proof}

% =====================================================================
\section{Double chains}\label{sec:dc}

\subsection{Setting and known facts}
We use the double chains of~\cite{FHLL20,LLNR2} (a concrete realization, with
the points on two circular arcs, is given in~\cite{LLNR}). A set of points
ordered by increasing $x$-coordinate is a \emph{cup} (resp.\ \emph{cap}) if it
is in convex position and all points except the first and the last lie below
(resp.\ above) the segment joining these two. For $p,q\ge1$, the double chain
$C_{p,q}$ is the union of a $p$-cup $\cA=\{a_1,\dots,a_p\}$ and a $q$-cap
$\cB=\{b_1,\dots,b_q\}$, each labelled from left to right, such that every
point of $\cB$ lies below every line spanned by two points of $\cA$, and every
point of $\cA$ lies above every line spanned by two points of $\cB$. We write
$n=p+q$. A reflection maps $C_{p,q}$ onto a set of the form $C_{q,p}$, so all
statements below are symmetric in $p$ and $q$.

Segments with both endpoints in $\cA$ (resp.\ $\cB$) are \emph{$A$-segments}
(resp.\ \emph{$B$-segments}), and the others are \emph{$AB$-segments}. The
segments $a_ia_{i+1}$ and $b_jb_{j+1}$ are the \emph{chain edges}. A hole that
is an $A$-segment (resp.\ $B$-segment) is an \emph{$A$-hole} (resp.\
\emph{$B$-hole}). We use the following known facts.

\begin{enumerate}
\item[(F1)] \cite[Remark~1]{FHLL20} If an $AB$-segment and an $A$-segment or a
  $B$-segment intersect, then they share an endpoint. Every chain edge is
  clean.
\item[(F2)] \cite[Figure~1]{LLNR2}, \cite[proof of Lemma~3]{FHLL20} The
  boundary of the convex hull of $C_{p,q}$ is the quadrilateral
  $a_1a_pb_qb_1$; in particular, $a_1b_1$ and $a_pb_q$ are clean.
\item[(F3)] \cite[Section~1.2]{LLNR2} All double chains $C_{p,q}$ with the same
  $p$ and $q$ have the same order type. By~\cite{LNR24}, the graph
  $D(C_{p,q})$ depends only on $p$ and $q$, which justifies the computations
  of Section~\ref{sec:comp}.
\end{enumerate}
The only new geometric fact we need is the following.

\begin{lemma}\label{lem:dc-convex4}
Let $X\subseteq C_{p,q}$ with $|X|=4$. Then $X$ is in convex position if and
only if $|X\cap\cA|\in\{0,2,4\}$.
\end{lemma}

\begin{proof}
If $X\subseteq\cA$ or $X\subseteq\cB$, then $X$ is a subset of a cup or a cap,
and hence in convex position. Let $X=\{a_i,a_j,b_k,b_l\}$. If $X$ were not in
convex position, one of its points would lie in the interior of the triangle
formed by the other three, say $b_k$ in the interior of $a_ia_jb_l$. Then the
line $\ell(b_kb_l)$, which passes through a vertex and an interior point of this
triangle, would separate $a_i$ from $a_j$, contradicting the fact that both lie
above every line spanned by two points of $\cB$. The other three cases are
analogous.

Conversely, let $|X\cap\cA|=1$, say $X=\{a,b_j,b_k,b_l\}$ with $j<k<l$. Since
$b_j,b_k,b_l$ lie on a cap, $b_k$ lies above $\ell(b_jb_l)$, and hence $b_l$
lies below $\ell(b_jb_k)$ and $b_j$ lies below $\ell(b_kb_l)$. The point $a$
lies above both lines. So $\ell(b_jb_k)$ separates $a$ from $b_l$, and
$\ell(b_kb_l)$ separates $a$ from $b_j$. This means that $a$ lies in the angle
opposite to the angle $b_jb_kb_l$ at its vertex $b_k$, and therefore $b_k$ lies
in the interior of the triangle $ab_jb_l$. Thus $X$ is not in convex position.
The case $|X\cap\cA|=3$ is symmetric.
\end{proof}

\subsection{Admissible sets of size four}

The following lemma extends the argument of~\cite[Proposition~1.6]{LLNR} and
of the proof of~\cite[Theorem~1.3(12)]{LLNR2}, where the set
$\{a_1a_2,b_1b_2,b_3b_4,b_5b_6\}$ is treated.

\begin{lemma}[Sufficiency]\label{lem:dc-suff}
Let $\alpha$ be a chain edge of $\cA$ and let $\beta_1,\beta_2,\beta_3$ be
pairwise vertex-disjoint chain edges of $\cB$. Then
$\{\alpha,\beta_1,\beta_2,\beta_3\}$ is admissible. The same holds with the
roles of $\cA$ and $\cB$ exchanged.
\end{lemma}

\begin{proof}
Let $\cH=\{\alpha,\beta_1,\beta_2,\beta_3\}$. By (F1) and
Remark~\ref{rem:clean}, the elements of $\cH$ are clean and pairwise disjoint,
and a segment not in $\cH$ meets an element of $\cH$ only at a common endpoint.
Let $e,e'\in\cP\setminus\cH$ with $e\cap e'\ne\emptyset$, and suppose that
$e\cup e'$ meets every element of $\cH$. Since $e$ and $e'$ meet the elements of $\cH$ only at
endpoints, and no point is an endpoint of two elements of $\cH$, the endpoints
of $e$ and $e'$ (at most four points) must include one endpoint of each element
of $\cH$. So $e$ and $e'$ have
no common endpoint, and exactly one of their endpoints, say an endpoint of $e$,
is in $\cA$ (namely, the one in $\alpha$). So $e$ is an $AB$-segment and $e'$ is a
$B$-segment, and they intersect without sharing an endpoint, contradicting
(F1). Hence some element of $\cH$ is disjoint from $e\cup e'$, and $\cH$ is
admissible by Lemma~\ref{lem:criterion}(a).
\end{proof}

\begin{lemma}[Structure]\label{lem:dc-struct}
Let $n\ge 9$ and let $\cH$ be an admissible set with $|\cH|\le4$. Then
$|\cH|=4$, the elements of $\cH$ are pairwise disjoint, none of them is an
$AB$-segment, and either exactly one of them is an $A$-segment and three are
$B$-segments, or exactly three are $A$-segments and one is a $B$-segment.
\end{lemma}

\begin{proof}
By Lemma~\ref{lem:four}, $|\cH|=4$, the elements are pairwise disjoint,
and no transversal of $\cH$ is in convex position. By
Lemma~\ref{lem:dc-convex4}, every transversal therefore contains exactly one or
exactly three points of $\cA$. If some element $e$ of $\cH$ were an
$AB$-segment, replacing in a transversal the endpoint of $e$ by the other
endpoint of $e$ would change the number of points of $\cA$ by exactly one, and
two consecutive integers cannot both lie in $\{1,3\}$. So every element is
an $A$-segment or a $B$-segment, the number of points of $\cA$ in any
transversal equals the number of $A$-segments in $\cH$, and this number is $1$
or $3$ (Figure~\ref{fig:struct}).
\end{proof}

\FigStruct

For later reference we recall the value of $\mu(D(C_{p,q}))$ for $n\ge9$.

\begin{proposition}[{\cite[Theorem~1.3]{LLNR2}}]\label{prop:dc-mu}
Let $p,q\ge1$ and $n=p+q\ge 9$. Then $\mu(D(C_{p,q}))=N-4$ if and only if
$\min\{p,q\}\ge2$ and $\max\{p,q\}\ge6$. Moreover, if $\min\{p,q\}=1$, then
$\mu(D(C_{p,q}))=N-5$.
\end{proposition}

\begin{proof}
For $n\ge9$, items~(9), (11) and~(12) of~\cite[Theorem~1.3]{LLNR2} give
$\mu(D(C_{4,5}))=\binom92-6$, $\mu(D(C_{5,5}))=\binom{10}2-5$,
$\mu(D(C_{1,q}))=\binom{q+1}2-5$ for $q\ge8$, and $\mu(D(C_{p,q}))=N-4$ when
$\min\{p,q\}\ge2$ and $\max\{p,q\}\ge6$. These are all the cases with $n\ge9$.
See also~\cite[Proposition~1.6]{LLNR}.
\end{proof}

\subsection{The mobile number}

\begin{lemma}\label{lem:dc-cycle}
If $n\ge12$, then $\Mob(D(C_{p,q}))\ge N-5$.
\end{lemma}

\begin{proof}
By (F1) and (F2), the $n$ segments
\[
a_1a_2,\ \dots,\ a_{p-1}a_p,\ a_pb_q,\ b_qb_{q-1},\ \dots,\ b_2b_1,\ b_1a_1
\]
(if $p=1$ the list starts with $a_1b_q$; if $q=1$ it is read analogously) are
clean, and they are the edges, in cyclic order, of a Hamiltonian cycle on
$C_{p,q}$. We denote them by $c_1,c_2,\dots,c_n$, so that $c_i$ and $c_{i+1}$
(indices modulo $n$) share an endpoint. Non-consecutive edges of this cycle
are vertex-disjoint, hence disjoint (Remark~\ref{rem:clean}). As $n\ge12$, the
segments $c_1,c_3,c_5,c_7,c_9,c_{11}$ are pairwise disjoint. Let
$\cF_0=\{c_1,c_3,c_5,c_7,c_9\}$, $U=\cP\setminus\cF_0$ and $g=c_{11}$. For
$f\in\cF_0$ we have $g\cap f=\emptyset$, and both $\cF_0$ and
$(\cF_0\setminus\{f\})\cup\{g\}$ consist of five pairwise disjoint clean
segments, so they are admissible by Lemma~\ref{lem:five}(i). The claim follows
from Lemma~\ref{lem:return} (Figure~\ref{fig:cycle}(a)).
\end{proof}

\begin{proof}[Proof of Theorem~\ref{thm:dc}]
(a) \emph{Sufficiency.} Let $p\ge4$ and $q\ge8$ (the other case is
symmetric). Let $\cH_0=\{a_1a_2,b_1b_2,b_3b_4,b_5b_6\}$ and
$U=\cP\setminus\cH_0$. The set $\cH_0$ is admissible by Lemma~\ref{lem:dc-suff}. For
$f=a_1a_2$ let $u_f=a_3a_4$, and for $f\in\{b_1b_2,b_3b_4,b_5b_6\}$ let
$u_f=b_7b_8$. In each case $u_f\in U$ and $u_f\cap f=\emptyset$ (vertex-disjoint
clean segments), and $(\cH_0\setminus\{f\})\cup\{u_f\}$ consists of one chain
edge of $\cA$ and three pairwise vertex-disjoint chain edges of $\cB$, so it is
admissible by Lemma~\ref{lem:dc-suff}. By Lemma~\ref{lem:return},
$\Mob(D(C_{p,q}))\ge N-4$ (Figure~\ref{fig:strategy}). The reverse inequality
holds by Theorem~\ref{thm:general}(a).

\emph{Necessity.} Let $U$ be a mobile mutual-visibility set with $|U|=N-4$, and
fix a sequence of legal moves that visits every segment. Every hole set
occurring in it is admissible of size four, so by Lemma~\ref{lem:dc-struct} it
contains one or three $A$-segments. A move replaces one hole by another, so
this number changes by at most one. Since it is always $1$ or $3$, it never
changes, and by symmetry we may assume that it equals $1$.
\begin{itemize}
\item The initial $A$-hole $\alpha$ is visited at some moment. The move that
  fills it comes from a segment $g$ with $g\cap\alpha=\emptyset$, which becomes
  a hole, so $g$ is an $A$-segment. Two disjoint $A$-segments have four
  distinct endpoints, hence $p\ge4$.
\item Let $\beta$ be a $B$-hole of the initial configuration. When $\beta$ is
  filled for the first time, the hole set changes from
  $\{\alpha',\beta,\beta',\beta''\}$ to $\{\alpha',g,\beta',\beta''\}$, where
  $\alpha'$ is the $A$-hole and $\beta',\beta''$ are the other two $B$-holes
  at that moment, and $g$ is a $B$-segment with $g\cap\beta=\emptyset$. By
  Lemma~\ref{lem:dc-struct}, $\beta,\beta',\beta''$ are pairwise
  vertex-disjoint, and $g$ is vertex-disjoint from $\beta'$ and $\beta''$. Also,
  $g$ and $\beta$ are vertex-disjoint since they are disjoint. Therefore
  $g,\beta,\beta',\beta''$ have eight distinct endpoints in $\cB$, and $q\ge8$.
\end{itemize}

(b) If $\min\{p,q\}\ge4$ and $\max\{p,q\}\ge8$, this is (a). Otherwise
$\Mob(D(C_{p,q}))\le N-5$ by (a) and Theorem~\ref{thm:general}(a), and
$\Mob(D(C_{p,q}))\ge N-5$ by Lemma~\ref{lem:dc-cycle}.
\end{proof}

\FigStrategy

\FigCycle

\begin{remark}\label{rem:dc}
Combining Theorem~\ref{thm:dc}(b) with Proposition~\ref{prop:dc-mu} (or
with~\cite[Theorem~1.3]{LLNR2} for $\mu_d,\mu_o,\mu_t$) proves
Corollary~\ref{cor:separation}. For instance, for $C_{3,9}$ the unique
$A$-hole of an admissible set of size four can never be filled, because no
$A$-segment is disjoint from it (Figure~\ref{fig:cycle}(b)). For every double
chain with $n\ge5$, Table~\ref{tab:dc} and Theorem~\ref{thm:dc} give
$\binom n2-8\le\Mob(D(C_{p,q}))\le\binom n2-4$.
\end{remark}

\FloatBarrier
\subsection{Point sets that are not double chains}\label{sec:necessary}
By Theorem~\ref{thm:dc}(a), a double chain $C_{p,q}$ with
$\Mob(D(C_{p,q}))=N-4$ has at least $4+8=12$ points. In this subsection
$P$ is any set of $n$ points in general position, not necessarily a double
chain. We show that $\Mob(D(P))=N-4$ forces $n\ge11$, and that $11$ points
are enough. The proof rests on two simple observations.

\begin{lemma}\label{lem:filler}
Let $n\ge9$, let $\cH$ be an admissible set with $|\cH|=4$, and suppose that a
legal move fills the hole $s\in\cH$ with the robot on $g$. Then both endpoints of $g$
lie in $P\setminus V(\cH)$, where $V(\cH)$ is the set of the eight endpoints of
the elements of $\cH$.
\end{lemma}

\begin{proof}
The new set of holes $(\cH\setminus\{s\})\cup\{g\}$ is admissible, so by
Lemma~\ref{lem:four} its elements are
pairwise vertex-disjoint. Thus $g$ has no endpoint in common with the three
elements of $\cH\setminus\{s\}$. Since $g\cap s=\emptyset$, it has no endpoint
in common with $s$ either.
\end{proof}

\begin{lemma}\label{lem:five-sets}
Let $n\ge9$ and let $\cE$ be a set of five pairwise disjoint segments of $\cP$.
Then some subset of $\cE$ with four elements is not admissible.
\end{lemma}

\begin{proof}
Choose one endpoint of each element of $\cE$. These five points are in general
position, so four of them are in convex position (this is the observation of
Esther Klein that started~\cite{ES35}). These four points form a transversal of
a subset of $\cE$ with four elements, and by Lemma~\ref{lem:four} this subset is
not admissible.
\end{proof}

\begin{figure}[ht]
\centering
\includegraphics{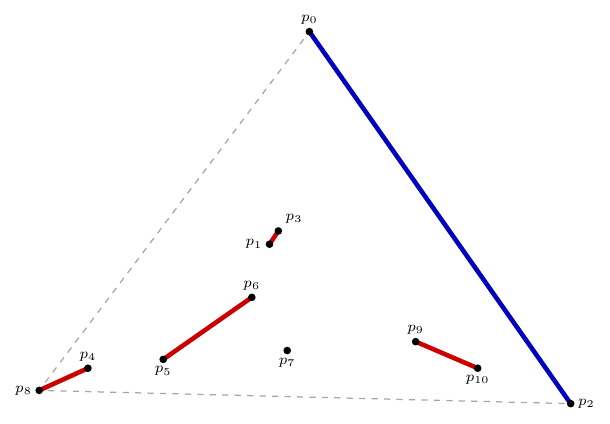}
\caption{The set $P_{11}$ of Proposition~\ref{prop:eleven}. Its convex hull is
the triangle $p_0p_2p_8$ (dashed). The red segments form the hole set
$\{13,48,56,9\,10\}$, one of the eight hole sets in the proof. The robot on the
segment $02$ (blue) is disjoint from the hole $48$ and can move to it; the new
hole set is $\{02,13,56,9\,10\}$.}
\label{fig:eleven}
\end{figure}

Let $P_{11}=\{p_0,\dots,p_{10}\}$ be the set of the eleven points
\[
\begin{gathered}
p_0=(5,57),\ p_1=(-4,9),\ p_2=(64,-27),\ p_3=(-2,12),\ p_4=(-45,-19),\
p_5=(-28,-17),\\ p_6=(-8,-3),\ p_7=(0,-15),\ p_8=(-56,-24),\ p_9=(29,-13),\
p_{10}=(43,-19),
\end{gathered}
\]
shown in Figure~\ref{fig:eleven}. No three of them are collinear.

\begin{proposition}\label{prop:eleven}
\begin{enumerate}
\item[(a)] Let $P$ be a set of $n$ points in general position. If
  $\Mob(D(P))=\binom n2-4$, then $n\ge11$.
\item[(b)] The set $P_{11}$ satisfies $\Mob(D(P_{11}))=\binom{11}2-4=51$.
\end{enumerate}
\end{proposition}

\begin{proof}
(a) For $5\le n\le8$, Proposition~\ref{prop:nine-small} gives
$\Mob(D(P))\le\binom n2-6$. Let $n\ge9$, and fix a mobile mutual-visibility set
with $N-4$ elements and a sequence of legal moves that occupies every segment.
Every hole set $\cH$ that occurs is admissible with $|\cH|=4$, so
$|V(\cH)|=8$ by Lemma~\ref{lem:four}. The initial holes must be occupied at some
moment, so at least one move is made.

If $n=9$, then $P\setminus V(\cH)$ is a single point, and by
Lemma~\ref{lem:filler} no move is possible, a contradiction.

Let $n=10$. For every hole set $\cH$ that occurs, $P\setminus V(\cH)$ consists of
two points, and we write $g_\cH$ for the segment joining them. By
Lemma~\ref{lem:filler}, every move from $\cH$ is made by the robot on $g_\cH$.
If it fills $s\in\cH$, the new hole set is $\cH'=(\cH\setminus\{s\})\cup\{g_\cH\}$,
the two points not in $V(\cH')$ are the endpoints of $s$, and so
$\cH'\cup\{g_{\cH'}\}=\cH\cup\{g_\cH\}$. So the set
$\cE=\cH\cup\{g_\cH\}$ is the same for every hole set that occurs, and every
hole set has the form $\cE\setminus\{e\}$ with $e\in\cE$. An element $e$ of
$\cE$ is occupied only when the hole set is $\cE\setminus\{e\}$, so all five
sets $\cE\setminus\{e\}$ occur and are admissible. Any two elements of $\cE$ lie
in one of them, so the elements of $\cE$ are pairwise disjoint by
Lemma~\ref{lem:four}. This contradicts Lemma~\ref{lem:five-sets}.

(b) We write $ij$ for the segment $p_ip_j$. The computer search of
Section~\ref{sec:comp} shows that the following eight sets of holes are
admissible and are joined by legal moves:
\[
\begin{gathered}
\{02,13,48,9\,10\},\ \{02,13,56,9\,10\},\ \{06,48,57,9\,10\},\
\{13,25,67,9\,10\},\\ \{13,27,48,56\},\ \{13,48,56,9\,10\},\
\{13,48,57,9\,10\},\ \{13,48,67,9\,10\}.
\end{gathered}
\]
No segment is a hole in all of them, so by Lemma~\ref{lem:components} and
Theorem~\ref{thm:general}(a),
$\Mob(D(P_{11}))=\binom{11}2-4=51$.
\end{proof}

The set $P_{11}$ is not a double chain: its convex hull is the triangle
$p_0p_2p_8$. The points $p_0,p_1,p_3$ lie above all the others, and some of
the holes above, such as $02$ and $06$, join one of these three points to one of
the other eight. In a double chain such segments are
never holes (Lemma~\ref{lem:dc-struct}). So the value $N-4$ is reached in more
ways than the double chains suggest.

We also have a sufficient condition that can be read off the point set, since
it involves only clean segments and convex position.

\begin{lemma}\label{lem:clean-adm}
Let $\cH$ be a set of four pairwise vertex-disjoint clean segments. If no
transversal of $\cH$ is in convex position, then $\cH$ is admissible. For
$n\ge9$ the converse also holds.
\end{lemma}

\begin{proof}
Let $e,e'\in\cP\setminus\cH$ with $e\cap e'\ne\emptyset$, and suppose that
$e\cup e'$ meets every element of $\cH$. By Remark~\ref{rem:clean}, $e$ and $e'$
meet the elements of $\cH$ only at common endpoints. No point is an endpoint of
two elements of $\cH$, so each of the four elements of $\cH$ contains a
different endpoint of $e$ or $e'$. As $e$ and $e'$ have at most four endpoints,
they have exactly four, and these form a transversal of $\cH$. Since $e$ and $e'$ intersect and have no common
endpoint, they cross, and so their four endpoints are in convex position. This
is a contradiction, and $\cH$ is admissible by Lemma~\ref{lem:criterion}(a). The
converse is part of Lemma~\ref{lem:four}.
\end{proof}

\begin{proposition}\label{prop:clean-suff}
Let $n\ge9$. Suppose that $P$ has a set $\cH$ of four pairwise vertex-disjoint
clean segments, no transversal of which is in convex position, such that for
every $s\in\cH$ there is a clean segment $g_s$ with no endpoint in $V(\cH)$ for
which no transversal of $(\cH\setminus\{s\})\cup\{g_s\}$ is in convex position.
Then $\Mob(D(P))=N-4$.
\end{proposition}

\begin{proof}
By Lemma~\ref{lem:clean-adm}, $\cH$ and every set
$(\cH\setminus\{s\})\cup\{g_s\}$ are admissible. Since $g_s$ and $s$ are clean
and vertex-disjoint, they are disjoint (Remark~\ref{rem:clean}). So
Lemma~\ref{lem:return}, applied with $u_s=g_s$, gives $\Mob(D(P))\ge N-4$, and
Theorem~\ref{thm:general}(a) gives equality.
\end{proof}

For example, the holes and the robots used in the proof of
Theorem~\ref{thm:dc}(a) satisfy these conditions. The condition is not
necessary: a computer check shows that $P_{11}$ has no set $\cH$ as in
Proposition~\ref{prop:clean-suff}. In fact, in $P_{11}$ no admissible set of
four holes allows each of its holes to be filled by a single move, so the robots
must pass through several different sets of holes.

% =====================================================================
\section{Small cases: computer search}\label{sec:comp}

\subsection{What the program computes}
For a fixed point set $P$, both $\mu(D(P))$ and $\Mob(D(P))$ are properties of
the finite graph $D(P)$, so they can be computed by an exhaustive search.
Since $D(P)$ depends only on the order type of $P$ (Section~\ref{sec:prelim}),
and all sets $C_n$, and all sets $C_{p,q}$ with the same $p$ and $q$, have the
same order type ((F3) in Section~\ref{sec:dc}), it is enough to use one
realization of each of these sets. We
computed both parameters for $C_n$ with $5\le n\le11$ and for $C_{p,q}$ with
$5\le p+q\le 11$. The results are shown in Tables~\ref{tab:convex}
and~\ref{tab:dc}. The computations for Section~\ref{sec:nine} use the same
programs and are described in the proof of Proposition~\ref{prop:nine-small}.

As in Section~\ref{sec:prelim}, we describe a position of the robots by its set
$\cH$ of holes. Think of every admissible set $\cH$ of size $h$ as a
\emph{state}. Two states are \emph{neighbours} if one is obtained from the other
by a single legal move, that is, a robot on a segment $g$ moves to a hole $f$
with $f\cap g=\emptyset$. Starting from a state $\cH_0$, the robots can reach
exactly the states in the \emph{class} of $\cH_0$, that is, the states that can
be joined to $\cH_0$ by a sequence of neighbours. A segment $f$ is occupied at
some moment if and only if some state of this class does not contain $f$. This
gives the following criterion. In the language of~\cite{FGL26}, the class of
$\cH_0$ is a connected component of the reconfiguration graph of
mutual-visibility sets under token sliding, and the criterion is also stated
there~\cite[Proposition~2.3]{FGL26}. We include the short proof.

\begin{lemma}\label{lem:components}
Let $\cH_0\subseteq\cP$ be admissible. Then $\cP\setminus\cH_0$ is a mobile
mutual-visibility set if and only if no segment belongs to every state of the
class of $\cH_0$.
\end{lemma}

\begin{proof}
The hole sets that occur in a sequence of legal moves starting from $\cH_0$ are
exactly the states of the class of $\cH_0$ that the sequence passes through. A
segment $f$ is occupied at some moment if and only if one of these states does
not contain $f$. If no segment lies in every state of the class, then for each
segment $f$ there is a state $\cH_f$ of the class with $f\notin\cH_f$. Moves are
reversible, so the robots can go from $\cH_0$ to $\cH_{f_1}$, back to $\cH_0$,
then to $\cH_{f_2}$, and so on over all segments, and every segment is occupied
at some moment. Conversely, a segment that lies in every state of the class is a
hole at every moment and is never occupied.
\end{proof}

Since every superset of an admissible set is admissible, $\mu(D(P))=N-h$ for
the smallest $h$ such that some state of size $h$ exists, and, by
Lemma~\ref{lem:components}, $\Mob(D(P))=N-h$ for the smallest $h$ such that some
class of states of size $h$ has no segment common to all its states.

For example, for $C_{10}$ the program finds states with $5$ holes, so
$\mu(D(C_{10}))=45-5=40$. However, every class of states with $5$ or $6$ holes
has a segment that is a hole in all of its states, so this segment can never be
reached by a robot. The first $h$ that works is $h=7$, and therefore
$\Mob(D(C_{10}))=45-7=38$ (Table~\ref{tab:convex}).

\begin{table}[htbp]
\centering\small
\begin{tabular}{lccccccc}
\toprule
$n$ & 5 & 6 & 7 & 8 & 9 & 10 & 11\\
\midrule
$\binom n2$ & 10 & 15 & 21 & 28 & 36 & 45 & 55\\
$\mu(D(C_n))$ & 5 & 9 & 14 & 20 & 29 & 40 & 50\\
$\mathrm{Mob}_\mu(D(C_n))$ & \textbf{4} & \textbf{8} & \textbf{12} & \textbf{19} & \textbf{28} & \textbf{38} & \textbf{49}\\
$\binom n2-\mathrm{Mob}_\mu(D(C_n))$ & 6 & 7 & 9 & 9 & 8 & 7 & 6\\
\bottomrule
\end{tabular}

\caption{Mutual-visibility and mobile mutual-visibility numbers of $D(C_n)$
for $5\le n\le 11$.}
\label{tab:convex}
\end{table}

\begin{table}[htbp]
\centering\footnotesize
\begin{tabular}{rcrrrr@{\qquad}rcrrrr}
\toprule
$n$ & $(p,q)$ & $\mu$ & $\mathrm{Mob}_\mu$ & $d_\mu$ & $d_{\mathrm{Mob}}$ & $n$ & $(p,q)$ & $\mu$ & $\mathrm{Mob}_\mu$ & $d_\mu$ & $d_{\mathrm{Mob}}$\\
\midrule
5 & $(1,4)$ & 5 & 4 & 5 & 6 & 9 & $(2,7)$ & 32 & 30 & 4 & 6\\
5 & $(2,3)$ & 4 & 4 & 6 & 6 & 9 & $(3,6)$ & 32 & 30 & 4 & 6\\
6 & $(1,5)$ & 10 & 8 & 5 & 7 & 9 & $(4,5)$ & 30 & 29 & 6 & 7\\
6 & $(2,4)$ & 9 & 8 & 6 & 7 & 10 & $(1,9)$ & 40 & 39 & 5 & 6\\
6 & $(3,3)$ & 9 & 8 & 6 & 7 & 10 & $(2,8)$ & 41 & 39 & 4 & 6\\
7 & $(1,6)$ & 15 & 14 & 6 & 7 & 10 & $(3,7)$ & 41 & 40 & 4 & 5\\
7 & $(2,5)$ & 15 & 14 & 6 & 7 & 10 & $(4,6)$ & 41 & 39 & 4 & 6\\
7 & $(3,4)$ & 15 & 13 & 6 & 8 & 10 & $(5,5)$ & 40 & 39 & 5 & 6\\
8 & $(1,7)$ & 22 & 21 & 6 & 7 & 11 & $(1,10)$ & 50 & 50 & 5 & 5\\
8 & $(2,6)$ & 24 & 21 & 4 & 7 & 11 & $(2,9)$ & 51 & 50 & 4 & 5\\
8 & $(3,5)$ & 22 & 21 & 6 & 7 & 11 & $(3,8)$ & 51 & 50 & 4 & 5\\
8 & $(4,4)$ & 22 & 20 & 6 & 8 & 11 & $(4,7)$ & 51 & 50 & 4 & 5\\
9 & $(1,8)$ & 31 & 30 & 5 & 6 & 11 & $(5,6)$ & 51 & 49 & 4 & 6\\
\bottomrule
\end{tabular}

\caption{Mutual-visibility and mobile mutual-visibility numbers of
$D(C_{p,q})$ for $5\le n=p+q\le 11$, $p\le q$, where
$d_\mu=\binom n2-\mu(D(C_{p,q}))$ and $d_{\mathrm{Mob}}=\binom
n2-\Mob(D(C_{p,q}))$.}
\label{tab:dc}
\end{table}

\subsection{The algorithm}
Our search follows the computer-assisted proofs of~\cite[Proposition~1.3]{LLNR}
and~\cite[Section~3]{LLNR2}. We first describe how to test whether a set $U$ of
segments is a mutual-visibility set of $D(P)$. We call this test
\algname{IsMV}$(U)$. It is the procedure \textsc{Visibles} of~\cite[Algorithm~1]{LLNR2},
applied to the pairs of elements of $U$, with the holes as the allowed internal
vertices.

As there, the distances $d(a,b)$ in $D(P)$ are computed once and given as
input to the test.
Let $\cH=\cP\setminus U$ be the set of holes. Two segments of $U$ that are
adjacent in $D(P)$ are always $U$-visible. For two distinct segments $a,b\in U$
with $a\cap b\ne\emptyset$, we must decide whether some shortest $a$--$b$ path
has all its internal vertices in $\cH$. By~\cite[Theorem~1.1]{LLNR},
$\operatorname{diam}(D(P))\le4$, with $\operatorname{diam}(D(P))=4$ only if
$n=5$, and $\operatorname{diam}(D(P))=2$ if $n\ge9$. So $d(a,b)\in\{2,3,4\}$,
and such a path has the form $a\,c\,b$, $a\,c\,c'\,b$ or $a\,c_1\,c_2\,c_3\,b$
with internal vertices in $\cH$, according to the value of $d(a,b)$.
Algorithm~\ref{alg:ismv} looks for such a path for every pair.

\begin{algorithm}[htbp]
\caption{\algname{IsMV}: testing whether $U$ is a mutual-visibility set of $D(P)$.}
\label{alg:ismv}
\Input{$D(P)$, the distances $d(a,b)$ in $D(P)$, and $U\subseteq V(D(P))$.}
\Output{\texttt{true} if $U$ is a mutual-visibility set of $D(P)$, and \texttt{false} otherwise.}
$\cH=V(D(P))\setminus U$\;
\ForEach{pair of distinct $a,b\in U$ with $a\cap b\ne\emptyset$}{
  \uIf{$d(a,b)=2$}{
    $found=$ there is $c\in\cH$ with $a\cap c=\emptyset$ and $c\cap b=\emptyset$\;
  }
  \uElseIf{$d(a,b)=3$}{
    $found=$ there are $c,c'\in\cH$ with $a\cap c=c\cap c'=c'\cap b=\emptyset$\;
  }
  \Else(\tcp*[h]{$d(a,b)=4$, only for $n=5$}){
    $found=$ there are $c_1,c_2,c_3\in\cH$ with $a\cap c_1=c_1\cap c_2=c_2\cap c_3=c_3\cap b=\emptyset$\;
  }
  \lIf{not $found$}{\Return{\texttt{false}}}
}
\Return{\texttt{true}}\;
\end{algorithm}

A path $a\,c\,b$, $a\,c\,c'\,b$ or $a\,c_1\,c_2\,c_3\,b$ found in this way has
length $d(a,b)$, so it is a shortest $a$--$b$ path, and its internal vertices
are holes. Hence \algname{IsMV}$(U)$ returns \texttt{true} exactly when $U$ is a
mutual-visibility set. For $n\ge9$ only the first case occurs, and the test
says that for every two segments $a,b\in U$ with $a\cap b\ne\emptyset$ there is
$f\in\cH$ with $f\cap(a\cup b)=\emptyset$, as in Lemma~\ref{lem:criterion}.

Algorithm~\ref{alg:mob} works as follows. For $h=0,1,2,\dots$ it does three
things.
\begin{enumerate}
\item[(1)] It lists all states of size $h$, using \algname{IsMV} (Algorithm~\ref{alg:ismv}). The first $h$
  for which the list is not empty gives $\mu(D(P))=N-h$.
\item[(2)] It splits the list into classes. Starting from a state $\cH_0$, it
  repeatedly tries all legal moves and collects every state that can be reached.
\item[(3)] For each class, it checks whether some segment is a hole in all its
  states. If no such segment exists, then by Lemma~\ref{lem:components} the
  robots can occupy every segment, and the algorithm stops with
  $\Mob(D(P))=N-h$.
\end{enumerate}
The algorithm always stops: $D(P)$ is connected for $n\ge5$, so with $h=N-1$
holes a single robot can walk to every vertex. For $n\ge9$ there are no states
with at most $3$ holes (Corollary~\ref{cor:mu}), so we may start at $h=4$.

\begin{algorithm}[htbp]
\caption{\algname{MobileSearch}: computing $\mu(D(P))$ and $\Mob(D(P))$.}
\label{alg:mob}
\Input{$D(P)=(V(D(P)),E(D(P)))$, with $N=|V(D(P))|$.}
\Output{$\mu(D(P))$, $\Mob(D(P))$, and the hole set $\cH_0$ of a mobile mutual-visibility set of size $\Mob(D(P))$.}
$\mu=$ NIL\;
\For{$h=0,1,2,\dots$}{
  $L=$ list of all $h$-subsets $\cH$ of $V(D(P))$ with \algname{IsMV}$(V(D(P))\setminus\cH)==\texttt{true}$\;
  \lIf{$L$ is empty}{\textbf{continue}}
  \lIf{$\mu==$ NIL}{$\mu=N-h$}
  mark every element of $L$ as unvisited\;
  \ForEach{unvisited $\cH_0\in L$}{
    mark $\cH_0$ as visited; $K=\{\cH_0\}$; $W=\{\cH_0\}$\tcp*{$K$ will be the class of $\cH_0$}
    \While{$W\neq\emptyset$}{
      remove a hole set $\cH$ from $W$\;
      \ForEach{$f\in\cH$ and $g\in V(D(P))\setminus\cH$ with $f\cap g=\emptyset$}{
        $\cH'=(\cH\setminus\{f\})\cup\{g\}$\tcp*{the robot on $g$ moves to $f$}
        \If{$\cH'\in L$ and $\cH'$ is unvisited}{
          mark $\cH'$ as visited; add $\cH'$ to $K$ and to $W$\;
        }
      }
    }
    \If{no segment belongs to every element of $K$}{
      \textbf{print} $V(D(P))\setminus\cH_0$ is a mobile mutual-visibility set\;
      \Return{$(\mu,\ N-h,\ \cH_0)$}\;
    }
  }
}
\end{algorithm}

%\paragraph{Implementation.}
The programs are written in C (the search) and Python (the construction of $D(P)$).
%with exact orientation tests). %The source code, the sequences of moves
%and the lists of order types used in Section~\ref{sec:nine} are included as
%supplementary material.

\FloatBarrier
% =====================================================================
\section{\texorpdfstring{The lower bound $\binom n2-9$}{The lower bound C(n,2)-9}}\label{sec:nine}

By~\cite[Theorem~1.2]{LLNR}, $\mu(D(P))\ge N-9$ for every $n\ge 5$, and
equality holds for the $7$-point set $P_7$ of~\cite[Proposition~1.3]{LLNR}.
Since $\Mob(D(P))\le\mu(D(P))$, no general lower bound better than $N-9$ is
possible for the mobile parameter. In this section we show that $N-9$ is indeed
a lower bound for $\Mob(D(P))$ when $P$ has at most $9$ points, when $P$
contains $10$ points in convex position, and when $n\ge412$.

\subsection{Ten segments are enough}
The results for large sets all come from the following lemma. In it, only one
robot moves.

\begin{lemma}\label{lem:ten}
Let $\cE\subseteq\cP$ be a set of ten segments such that every segment
$s\in\cP$ meets at most four elements of $\cE\setminus\{s\}$. Then
$\Mob(D(P))\ge N-9$.
\end{lemma}

\begin{proof}
For $e\in\cE$ put $\cH_e=\cE\setminus\{e\}$, a set of nine segments. We first
show that $\cH_e$ is admissible. Let $a,b\in\cP\setminus\cH_e$ with
$a\cap b\ne\emptyset$. Neither $a$ nor $b$ is in $\cH_e$, so by hypothesis each
of them meets at most four elements of $\cH_e$. Thus $a\cup b$ meets at most
eight of the nine elements of $\cH_e$, and some element of $\cH_e$ is disjoint
from $a\cup b$. By Lemma~\ref{lem:criterion}(a), $\cH_e$ is admissible.

Now let $\Gamma$ be the graph with vertex set $\cE$ in which two segments are
adjacent when they are disjoint. By hypothesis, every $e\in\cE$ meets at most
four of the other nine elements of $\cE$, so $e$ has at least five neighbours
in $\Gamma$. If $e$ and $e'$ are not adjacent, their neighbours lie among the
other eight vertices, and two sets of at least five elements in a set of eight
elements intersect. So any two vertices of $\Gamma$ are adjacent or have a
common neighbour, and $\Gamma$ is connected.

Place robots on all segments of $\cP\setminus\cH_e$, for some $e\in\cE$, so that
the holes are the elements of $\cH_e$ and one robot sits on $e$. If $e'\in\cH_e$
is disjoint from $e$, the robot on $e$ may move to $e'$: the new set of holes
is $\cH_{e'}$, which is admissible. So this robot can follow any walk in
$\Gamma$. Let it follow a closed walk that passes through every vertex of
$\Gamma$. Then every element of $\cE$ is occupied at some moment, and all other
segments are occupied all the time. Hence $\cP\setminus\cH_e$ is a mobile
mutual-visibility set with $N-9$ elements.
\end{proof}

\subsection{Convex polygons and clean segments}
To find ten segments as in Lemma~\ref{lem:ten}, we use two kinds of segments:
sides of the convex hull of a set of points in convex position, and clean
segments. Recall from Section~\ref{sec:prelim} that a segment is clean when no
segment of $\cP$ crosses it, that every side of the convex hull of $P$ is clean,
and that two clean segments are disjoint if and only if they have no common
endpoint (Remark~\ref{rem:clean}).

\begin{lemma}\label{lem:nine-sides}
Let $Q\subseteq P$ be a set of $k\ge3$ points in convex position, and let
$s\in\cP$ have exactly $j$ endpoints in $Q$. If $s$ is a side of the convex
hull of $Q$, then $s$ meets exactly two other sides. Otherwise, $s$ meets at
most $2+j$ sides.
\end{lemma}

\begin{proof}
The first statement holds because only consecutive sides meet. Let $s$ not be a
side, and let $K$ be the boundary of the convex hull of $Q$. By general
position, the line through $s$ contains no side of $K$, so $s$ meets $K$ in at
most two points. A point of $K$ lies on two sides if it is a vertex, that is, a
point of $Q$, and on exactly one side otherwise. By general position, a point
of $s$ that belongs to $P$ is an endpoint of $s$, so at most $j$ of the points
of $s\cap K$ are vertices. Therefore $s$ meets at most $2+j$ sides.
\end{proof}

\begin{lemma}\label{lem:two-clean}
Let $n\ge4$, and let $m$ be the number of vertices of the convex hull of $P$.
\begin{enumerate}
\item[(a)] There are $\lfloor m/2\rfloor$ pairwise disjoint clean segments,
  namely sides of the convex hull of $P$.
\item[(b)] There are two disjoint clean segments.
\end{enumerate}
\end{lemma}

\begin{proof}
(a) If $v_1,\dots,v_m$ are the vertices of the convex hull of $P$ in cyclic
order, the sides $v_1v_2,v_3v_4,\dots$ have no common endpoints. They are
clean, so they are pairwise disjoint.

(b) If $m\ge4$, this follows from (a). Let $m=3$, so the convex hull of $P$ is a
triangle $v_1v_2v_3$ and, as $n\ge4$, the other points of $P$ lie inside it.
We adapt~\cite[Proposition~3.16]{LLNR}. Let $u$ be a point of
$P\setminus\{v_1,v_2,v_3\}$ farthest from the line through $v_1$ and $v_2$, and
let $L$ be the closed half-plane bounded by the line through $u$ parallel to
$v_1v_2$ that does not contain $v_3$. Every point of $P\setminus\{v_3\}$ lies in
$L$. Let $s\in\cP$ with $s\ne v_3u$. If $v_3$ is
an endpoint of $s$, then $s$ and $v_3u$ meet only at $v_3$, since no three
points of $P$ are collinear. Otherwise $s$ lies in $L$, and
$L\cap v_3u=\{u\}$, so $s$ meets $v_3u$ at most at the point $u$, which is an
endpoint of $v_3u$. In both cases $s$ does not cross $v_3u$, so $v_3u$ is
clean. It has no common endpoint with the clean
side $v_1v_2$, so these two segments are disjoint.
\end{proof}

\subsection{Large sets}

\begin{lemma}\label{lem:mixed}
Let $\cA$ be a set of $a$ pairwise disjoint clean segments, and let
$Q\subseteq P$ be a set of $k\ge3$ points in convex position such that no point
of $Q$ is an endpoint of an element of $\cA$. If $a+k\ge10$, then
$\Mob(D(P))\ge N-9$.
\end{lemma}

\begin{proof}
If $a>10$ we keep only ten elements of $\cA$, so we may assume $a\le10$. Then
$k\ge10-a$, and we let $\cE$ consist of the $a$ elements of $\cA$ and of
$10-a$ sides of the convex hull of $Q$. These sides have their endpoints in $Q$,
so they are not in $\cA$, and $|\cE|=10$. We check the hypothesis of
Lemma~\ref{lem:ten}.

Let $s\in\cP$. Let $i$ be the number of endpoints of $s$ that are endpoints of
elements of $\cA$, and let $j$ be the number of endpoints of $s$ in $Q$. These
are different points, so $i+j\le2$. An element of $\cA\setminus\{s\}$ is clean,
so by Remark~\ref{rem:clean} it meets $s$ only at a common endpoint. Since the
elements of $\cA$ have no common endpoints, $s$ meets at most $i$ of them. By
Lemma~\ref{lem:nine-sides}, $s$ meets at most $2+j$ of the chosen sides other
than $s$. In total, $s$ meets at most $i+j+2\le4$ elements of
$\cE\setminus\{s\}$, and Lemma~\ref{lem:ten} gives the result.
\end{proof}

For $t\ge3$, let $\mathrm{ES}(t)$ be the least integer such that every set of
$\mathrm{ES}(t)$ points in general position contains $t$ points in convex
position. Erd\H{o}s and Szekeres~\cite{ES35} proved that this number exists. We
use $\mathrm{ES}(6)=17$~\cite{SP06} and the bound
$\mathrm{ES}(t)\le\binom{2t-5}{t-2}-\binom{2t-8}{t-3}+2$ of Mojarrad and
Vlachos~\cite{MV16}, which gives $\mathrm{ES}(7)\le113$ and
$\mathrm{ES}(8)\le408$.

\begin{theorem}\label{thm:nine}
Let $P$ be a set of $n$ points in general position, and let $m$ be the number of
vertices of its convex hull. Then $\Mob(D(P))\ge N-9$ in each of the
following cases:
\begin{enumerate}
\item[(a)] $P$ contains $10$ points in convex position;
\item[(b)] $n\ge412$;
\item[(c)] $m\ge6$ and $n\ge119$;
\item[(d)] $m\ge8$ and $n\ge25$.
\end{enumerate}
\end{theorem}

\begin{proof}
(a) Apply Lemma~\ref{lem:mixed} with $\cA=\emptyset$ and $Q$ the $10$ points.

(b) By Lemma~\ref{lem:two-clean}(b), there is a set $\cA$ of two disjoint clean
segments. The other $n-4\ge408\ge\mathrm{ES}(8)$ points of $P$ contain a set $Q$
of $8$ points in convex position, and Lemma~\ref{lem:mixed} applies with
$a=2$ and $k=8$.

(c) By Lemma~\ref{lem:two-clean}(a), there is a set $\cA$ of three pairwise
disjoint clean segments. The other $n-6\ge113\ge\mathrm{ES}(7)$ points contain
$7$ points in convex position, and Lemma~\ref{lem:mixed} applies with $a=3$ and
$k=7$.

(d) In the same way, with four pairwise disjoint sides of the convex hull of $P$
and $6$ points in convex position among the other $n-8\ge17=\mathrm{ES}(6)$
points.
\end{proof}

\subsection{Small sets}
Recall from Section~\ref{sec:prelim} that $D(P)$ depends only on the order type
of $P$. For $n=5,6,7,8,9$ there are $3$, $16$, $135$, $3315$ and $158{,}817$
order types~\cite{AAK01}.

\begin{proposition}\label{prop:nine-small}
For every set $P$ of $n\in\{5,6,7,8,9\}$ points in general position,
$\Mob(D(P))\ge\binom n2-9$. Equality holds for exactly $5$ of the $135$ order
types with $n=7$ (among them that of $P_7$, for which
$\Mob(D(P_7))=\mu(D(P_7))=12$), for exactly $137$ of the $3315$ order types
with $n=8$, and for exactly one of the $158{,}817$ order types with $n=9$. For
$n\in\{5,6\}$ the inequality is strict. Moreover, $\Mob(D(P))\le\binom n2-6$
for every $n\in\{5,6,7,8\}$.
\end{proposition}

\begin{proof}[Computer-assisted proof]
It suffices to check one set of points for each order type. We used one
realization of each of the $3$, $16$, $135$, $3315$ and $158{,}817$ order types
with $n=5,6,7,8,9$, respectively, as listed in the database
of~\cite{AAK01}. For every one of these sets, the program of
Section~\ref{sec:comp} computed $\Mob(D(P))$. The number $\binom n2-\Mob(D(P))$
of holes is always at most $9$, it equals $9$ exactly in the cases counted in
the statement, and for $n\le8$ it is always at least $6$.
\end{proof}

For $n=8$ the two parameters behave differently. The computation above
also gives $\mu(D(P))\ge\binom82-8$ for every set $P$ of $8$ points, whereas
$\Mob(D(P))=\binom82-9$ for $137$ of them. For these $137$ sets we have
$\Mob(D(P))<\mu(D(P))$, so mobility costs at least one extra hole.

For $n\ge10$ a complete search is out of reach, since there are already
$14{,}309{,}547$ order types with $10$ points~\cite{AAK01}. This leaves the
following question.

\begin{question}\label{q:nine}
Is $\Mob(D(P))\ge\binom n2-9$ for every set $P$ of $n$ points in general
position with $10\le n\le 411$?
\end{question}

\section{Concluding remarks}\label{sec:final}

We have shown that, for large $n$, the mobile mutual-visibility number of
$D(P)$ lies in the same narrow window as the mutual-visibility number:
$\binom n2-5\le\Mob(D(P))\le\binom n2-4$. For points in convex position and for
double chains we found its exact value. The main new phenomenon is that a set of
four holes may leave a mutual-visibility set and still be useless for the
robots, because one of the holes can never be reached. This is why, on infinitely
many double chains, the mobile parameter is one less than $\mu$, $\mu_d$,
$\mu_o$ and $\mu_t$, although these four static parameters coincide for all
but finitely many order types. We end with some open problems.

\textbf{1.} Which point sets satisfy $\Mob(D(P))=\binom n2-4$? Such a set has
at least $11$ points (Proposition~\ref{prop:eleven}), and by
Lemma~\ref{lem:four} it contains four pairwise disjoint segments, no transversal
of which is in convex position, whose removal leaves a mobile mutual-visibility
set. Proposition~\ref{prop:clean-suff} gives a sufficient condition, but
$P_{11}$ shows that it is not necessary. A characterization in terms of the
geometry of $P$ is still missing.

\textbf{2.} By Corollary~\ref{cor:P2}, for large $n$ the second part of
Problem~(P2) of~\cite{DLRY}, restricted to disjointness graphs, asks which of
the two values $\mu(D(P))$ and $\mu(D(P))-1$ is taken by $\Mob(D(P))$. We
answered this for convex sets and double chains, but the general case is open. The
first part of~(P2), about the mobile general position number of $D(P)$, is also
open.

\textbf{3.} Question~\ref{q:nine} asks whether $\Mob(D(P))\ge\binom n2-9$ for
all $P$ with $10\le n\le 411$. The complete answer for $n\le9$
(Proposition~\ref{prop:nine-small}) suggests that it is positive. A proof seems to need a new way of choosing the ten segments of
Lemma~\ref{lem:ten} in sets with few clean segments and few points in convex
position.

\textbf{4.} For small $n$, $\Mob$ and $\mu_t$ are incomparable on disjointness
graphs. It would be interesting to compare $\Mob$ with $\mu_d$ and $\mu_o$ as
well, and to study the completely mobile version of the problem~\cite{STEKB},
in which every robot must visit every vertex. In our strategies only one or two
robots move, so they give no information on that parameter.

\section*{Declaration of AI use}
An AI assistant (Claude, Anthropic) was used to search the literature, to draft
portions of the text, for copy-editing, and to write the computer programs used
for the small cases (Section~\ref{sec:comp} and
Proposition~\ref{prop:nine-small}), which the authors then checked.
Some of the proof ideas came up in discussions with it. The authors
checked every proof and every computation, and they are solely responsible for
the content of the paper.

\end{document}